\documentclass[preprint,11pt,nopreprintline]{elsarticle}
\journal{Journal of Pure and Applied Algebra}

\usepackage[T1]{fontenc}
\usepackage{lmodern,amsmath,amssymb,amsthm,mathtools,microtype}
\usepackage[a4paper,textwidth=6.22in,textheight=9.72in,centering]{geometry}
\usepackage[hidelinks]{hyperref}
\newcommand{\doiurl}[1]{\par\nopagebreak\url{https://doi.org/#1}}
\hypersetup{pdftitle={Algebraically closed division rings and the central Nullstellensatz},pdfauthor={Elad Paran}}
\newtheorem{theorem}{Theorem}[section]
\newtheorem{corollary}[theorem]{Corollary}
\newtheorem{lemma}[theorem]{Lemma}
\newtheorem{proposition}[theorem]{Proposition}

\theoremstyle{remark}
\newtheorem{remark}[theorem]{Remark}
\newcommand{\Q}{\mathbb Q}
\newcommand{\Z}{\mathbb Z}
\newcommand{\N}{\mathbb N}
\newcommand{\AS}{Amitsur--Small}
\newcommand{\cent}{\mathrm C}
\newcommand{\lc}{\operatorname{lc}}

\newcommand{\res}[1]{\overline{#1}}
\newcommand{\series}{\mathcal D}
\newcommand{\dd}{\partial}

\newcommand{\F}{\mathbb F}
\newcommand{\GL}{\operatorname{GL}}
\newcommand{\NS}{\mathcal N}
\allowdisplaybreaks[1]

\begin{document}
\begin{frontmatter}

\title{Algebraically closed division rings\\ and the central Nullstellensatz}

\author[ou]{Elad Paran\corref{cor}}
\cortext[cor]{Corresponding author}
\ead{paran@openu.ac.il}
\address[ou]{Department of Mathematics and Computer Science, The Open University of Israel,\\
1 University Road, P.O. Box 808, Ra'anana 4353701, Israel}

\begin{abstract}
We construct, in each characteristic, an algebraically closed
division ring $D$ in which the centralizer of an element is not algebraically
closed. This answers a question of Aryapoor. In each case we exhibit a
maximal left ideal of $D[x,y]$ whose intersection with $D[x]$ is not
maximal. These examples also give a negative answer to the open question
of whether every algebraically closed division ring is an \AS{} ring.
In positive characteristic we also give examples in which the weak
central Nullstellensatz holds in $n$ variables if and only if $n\leq r$,
for any prescribed positive integer $r$. In the characteristic zero example
every maximal commutative subfield of $D$ is algebraically closed.
\end{abstract}

\end{frontmatter}
\thispagestyle{plain}

\section{Introduction}

In \cite[\S5.2, Question~1]{Ary}, Aryapoor raised the following question.

\begin{center}
\itshape Does there exist a right algebraically closed division ring\\
that is not centrally algebraically closed?
\end{center}

We answer this question in the affirmative in every characteristic.

Let us recall the terminology. Let $D$ be a division ring with center $Z(D)$
and let $D[x_1,\ldots,x_n]$ denote the ring of polynomials in $n$ central variables
over $D$. We say that $D$ is \emph{algebraically closed} if every
nonconstant polynomial
\[
             f=a_0+a_1x+\cdots+a_mx^m\in D[x]
\]
admits a zero in $D$, i.e., there exists $b\in D$ such that
$f(b)=a_0+a_1b+\cdots+a_mb^m=0$. Since $f(b)=0$ if and only if $x-b$
is a right factor of $f$, this amounts to saying that every irreducible
polynomial in $D[x]$ is linear. In particular, right and left algebraic closedness are equivalent.

Denote by $D_c^n$ the set of all points of $D^n$ with pairwise commuting
coordinates. Following Aryapoor \cite{Ary}, we say that $D$ is
\emph{centrally algebraically closed} if the centralizer
$\cent_D(a_1,\ldots,a_m)$ is algebraically closed for every $m$ and every
$(a_1,\ldots,a_m)\in D_c^m$. We prove the following.

\begin{theorem}\label{main}
In each characteristic there exists a countable algebraically closed
division ring $D$ with an element $s$ such that $\cent_D(s)$ is not
algebraically closed. Moreover, there exists a maximal left ideal $M$
of $D[x,y]$ such that $M\cap D[x]$ is not maximal in $D[x]$.
\end{theorem}

Let us explain the connection with the central Nullstellensatz.
For $a=(a_1,\ldots,a_n)\in D_c^n$, the polynomials vanishing at
$a$ form the maximal left ideal
\[
                 \langle x_1-a_1,\ldots,x_n-a_n\rangle
\]
of $D[x_1,\ldots,x_n]$. Here and below angular brackets denote generation
as a left ideal. We say that the \emph{weak central Nullstellensatz} holds
over $D$ in $n$ variables, and write $\NS_n(D)$, if every maximal left
ideal is of this form. For instance, Alon and the author proved in
\cite{AP} that $\NS_n(\mathbb H)$ holds for every $n$, where $\mathbb H$
is Hamilton's real quaternion algebra. Aryapoor proved that $\NS_n(D)$
holds for every $n$ if and only if $D$ is centrally algebraically closed
\cite[Theorem~4.4]{Ary}.

In \cite{AS}, Amitsur and Small asked whether the intersection of a maximal
left ideal of $D[x_1,\ldots,x_n]$ with $D[x_1,\ldots,x_k]$ is necessarily
maximal for $1\leq k<n$. In \cite{CP}, Chapman and the author gave a
negative answer and called $D$ an \emph{\AS{} ring} if the answer is
positive for all $n,k$ and all maximal left ideals. If $D$ is algebraically
closed, the \AS{} property is equivalent to the validity of $\NS_n(D)$ for every $n$
\cite[Theorem~4.2]{CP}. Thus Theorem~\ref{main} also answers in the
negative the question we raised in \cite[\S7, Question~3]{Survey} of
whether every algebraically closed division ring is an \AS{} ring.

In the examples of \cite{CP}, as well as in all the centrally finite
counterexamples of \cite{Finite}, one can take $n=2$, $k=1$. In
\cite[Remark~3.14]{Survey} we asked whether this is always the case.
The following shows that the least possible $n$ may be arbitrarily large.

\begin{theorem}\label{many}
Let $p$ be a prime number and let $r\geq1$. There exists a countable
algebraically closed division ring $D$ of characteristic $p$, locally finite
over its center, for which $\NS_n(D)$ holds if and only if $n\leq r$.
For each $n>r$ there exists a maximal left ideal $M$ in $D[x_1,\ldots,x_n]$
such that $M\cap D[x_1,\ldots,x_k]$ is not maximal for any $1\leq k<n$.
\end{theorem}

In particular, taking $r=2$, we get a division ring which is not an
\AS{} ring, although every maximal left ideal in $D[x,y]$ intersects
$D[x]$ in a maximal left ideal.

We find it instructive to begin with the case $p=2$ of
Theorem~\ref{main}. We construct elements $u,v\in D$ such that $u^2,v^2$
are central and have no commuting square roots in $D$. The left ideal
we consider is simply $\langle (x-u)^2,y-v\rangle$. Its maximality is
then immediate, since the quotient has dimension two over $D$ and a
one-dimensional quotient would give commuting square roots.
We give the example in \S\ref{two}, postponing the proof of
Lemma~\ref{matrixstep} to \S\ref{rankproof}. In \S\ref{positive}
we treat arbitrary positive characteristic, and in \S\ref{several}
we prove Theorem~\ref{many}.

In characteristic zero any two elements $a,b$ of the center $F$ of an
algebraically closed division ring $D$ have commuting square roots. Indeed,
$F(\sqrt a,\sqrt b)$ is a finite separable extension of $F$, hence simple,
and the minimal polynomial of a primitive element has a zero in $D$.
In fact, we shall see that a counterexample in characteristic zero cannot
even be algebraic over its center. In \S\S\ref{zero}--\ref{finish} we
construct one using a division ring of Puiseux series. In this example
the center and every maximal commutative subfield are algebraically
closed, but a quadratic polynomial with coefficients in the centralizer
of a certain element $s$ has no zero in $\cent_D(s)$.

One observation common to the two constructions is worth mentioning.
Given $f=\sum_i a_ix^i\in D[x]$ and $b\in D$, in order to find a
conjugate of $b$ which is a zero of $f$, it suffices to find a nonzero
solution of a linear equation over the center. Indeed, for $g\ne0$,
\begin{equation}\label{linear}
                  f(gbg^{-1})g=\sum_i a_i g b^i .
\end{equation}
In positive characteristic we shall obtain such a $g$ by means of
companion matrices. In characteristic zero we shall find its coefficients
successively by solving linear differential equations.

\newpage
\section{An example in characteristic two}\label{two}

\begin{theorem}\label{squares}
There exists a countable algebraically closed division ring $D$ of
characteristic two with elements $u,v$ such that
\[
                    u^2,v^2\in Z(D),\qquad uv+vu=1,
\]
and no square root of $u^2$ commutes with any square root of $v^2$.
In particular, $\cent_D(v)$ is not algebraically closed and
\[
                   M=\langle (x-u)^2,y-v\rangle
\]
is a maximal left ideal of $D[x,y]$, whereas $M\cap D[x]=D[x](x-u)^2$
is not maximal in $D[x]$.
\end{theorem}

Put $k=\F_2(a,b)$, where $a,b$ are independent indeterminates. Start with
\[
       U=\begin{pmatrix}0&a\\1&0\end{pmatrix},\qquad
       V=X\begin{pmatrix}0&b\\1&0\end{pmatrix}X^{-1},
\]
where the four entries of $X$ are independent indeterminates over $k$.
Then $U^2=aI$, $V^2=bI$.

Let $A$ be the ring generated by $U,V$ over $k$. In this section we
allow also inversion of nonsingular matrices when generating a ring.

We repeat the following operation. Given a monic nonconstant $f\in A[x]$,
take a monic irreducible factor $q$ of $\det f$ over the rational
function field in the indeterminates used so far. Write $n$ for the
size of the matrices in $A$ and $m=\deg q$. Enlarge $A$ by identifying
$B$ with $B\otimes I_m$ and adjoining the coefficients of $q$ as
scalars and the matrix
\[
                       Y(I_n\otimes C(q))Y^{-1},
\]
where $C(q)$ is the companion matrix of $q$ and $Y$ is an $nm\times nm$
matrix of new indeterminates.

\begin{lemma}\label{matrixstep}
At each stage $A$ is a division ring, and the above operation gives
a zero of $f$ at the next stage. Moreover, every nonzero matrix in
$A[\sqrt a,\sqrt b]$ has rank at least half its size.
\end{lemma}

\begin{proof}[Proof of Theorem~\ref{squares}]
Since each $A$ is countable, we can list its monic nonconstant
polynomials. Taking the pairs (stage, index) in order of increasing
sum, we eventually treat every polynomial on every list. By
Lemma~\ref{matrixstep} the union $D$ is a countable algebraically closed
division ring.

Suppose that $P^2=aI$, $Q^2=bI$ and $PQ=QP$ at some stage of size $n$.
Then
\[
                   S=P-\sqrt a I,\qquad T=Q-\sqrt b I
\]
commute and have square zero. Since $\operatorname{im}T\subseteq\ker T$,
we have $\operatorname{rank}T\leq n/2$. Applying the same argument to
$S$ on $\operatorname{im}T$, we get
\[
                   \operatorname{rank}(ST)\leq\tfrac12\operatorname{rank}T
                                        \leq n/4 .
\]
But $ST\ne0$, since $1,\sqrt a,\sqrt b,\sqrt{ab}$ are linearly
independent over the rational function field and the coefficient of
$\sqrt{ab}$ in $ST$ is $I$. This contradicts Lemma~\ref{matrixstep}.

Since $U,V$ have trace zero, $UV+VU=cI$, where $c=\operatorname{tr}(UV)$.
Thus $c$ is central, and $c\ne0$ since at $X=I$ it specializes to $a+b$.
Take $u=U$, $v=c^{-1}V$. Then $uv+vu=1$, and multiplication by $c$
takes square roots of $v^2$ to square roots of $b$. In particular $x^2-a$ has no zero in $\cent_D(v)$.

Finally, $(x-u)^2=x^2-a$ is central. Substitution of $v$ on the right
for $y$ identifies $D[x,y]/M$ with $D[x]/D[x](x-u)^2$ as a left
$D[x]$-module, giving the stated intersection. A proper nonzero quotient
as a $D[x,y]$-module would have dimension one over $D$. Denoting the
image of $1$ by $e$, write $xe=we$. Then $w^2=a$ and, since $ye=ve$,
the equality $xye=yxe$ gives $wv=vw$, a contradiction.
\end{proof}

\newpage
\section{Proof of Lemma~\ref{matrixstep}}\label{rankproof}

To prove Lemma~\ref{matrixstep} we shall apply the same dimension
argument twice, first over the rational function field and then over
the field obtained by adjoining $\sqrt a,\sqrt b$. We give the
argument in a form suitable also for \S\S\ref{positive} and \ref{several}.

\subsection{The substitutions}
Let $k$ be an infinite field of characteristic $p>0$ and put $P_0=F_0=k$.
We start either with $n_0=1$ or with $n_0=p$ and $U=C(x^p-a)$ for
some $a\in k\setminus k^p$. At step $i\geq1$, take a monic irreducible
$q_i\in F_{i-1}[x]$ and a common multiple $n_i$ of $n_{i-1}$ and
$\deg q_i$. Put
\[
 m_i=\frac{n_i}{n_{i-1}},\qquad h_i=\frac{n_i}{\deg q_i},\qquad
 C_i=I_{h_i}\otimes C(q_i),\qquad P_i=P_{i-1}(X_i),
\]
where $X_i$ is an $n_i\times n_i$ matrix of new indeterminates.
The field $F_i$ is defined below.

On $P_s$ make the following substitutions for $1\leq i\leq s$, fixing
$k$ and all the matrices not explicitly mentioned.
\begin{itemize}
\item[\textup{(C)}] Replace $X_i$ by $X_iH$, where
$H\in\GL_{n_i}(P_{i-1})$ commutes with $C_i$.
\item[\textup{(R)}] Given $S\in\GL_{m_i}(k)$, put
$S_j=I_{n_{i-1}}\otimes S\otimes I_{n_j/n_i}$ for $i\leq j\leq s$.
Replace $X_j$ by $S_j^{-1}X_j$ for all these $j$.
\end{itemize}
If $n_0=p$, include also in \textup{(R)} a row substitution at level
zero for every $S\in\GL_p(k)$ commuting with $U$. In this case
$S_j=S\otimes I_{n_j/p}$ for $0\leq j\leq s$, and all $X_j$ are
replaced by $S_j^{-1}X_j$.

Let $F_s$ be the subfield of $P_s$ fixed by all these substitutions.
Let $D_s$ consist of the matrices $B\in M_{n_s}(P_s)$ fixed by
\textup{(C)} and carried to $S_s^{-1}BS_s$ by \textup{(R)}.
Thus $F_s\subseteq Z(D_s)$, and $U\in D_0$ if $n_0=p$.
We have $F_{s-1}\subseteq F_s$, and $B\mapsto B\otimes I_{m_s}$
embeds $D_{s-1}$ in $D_s$. Also
\[
                  Z_s=X_s C_s X_s^{-1}\in D_s,\qquad q_s(Z_s)=0 .
\]
Indeed, the earlier substitutions fix the entries of $C_s$, and the
matrices $H$ at the $s$th step commute with $C_s$.

\begin{lemma}\label{rank}
Let $(T,e)=(k,1)$ or let $T$ be an extension of $k$ with $T^p\subseteq k$
and $e=p$. Extend the substitutions to $TP_s$ by fixing $T$. Suppose
that a subspace $W$ of $(TP_s)^{n_s}$ is stable under the following
operations on columns.
\begin{enumerate}
\item Apply a substitution \textup{(C)}.
\item Apply a substitution \textup{(R)} and multiply the resulting column
on the left by $S_s$.
\end{enumerate}
Then $n_s\mid e\dim_{TP_s}W$.
\end{lemma}

For later use, note that if $T=k$, the lemma implies that $D_s$ is
a division ring. Indeed, for $B\in D_s$, its kernel is stable under
the indicated operations, since for a row substitution $\sigma$ we have
\[
         Bw=0\quad\Longrightarrow\quad
         S_s^{-1}BS_s\sigma(w)=0 .
\]
Thus a nonzero $B$ is invertible, and its inverse satisfies the same
substitution rules. The same argument for general $T$ shows that
\begin{equation}\label{rankconsequence}
          n_s\mid e\operatorname{rank}B \qquad (B\in D_s[T]),
\end{equation}
where the elements of $T$ are viewed as scalars.

\subsection{Specialization at the origin}

We first record an observation which allows us to work with polynomial
columns instead of columns of rational functions.

Let $R=K[X]$, where $X=(x_1,\ldots,x_b)$, $b\geq1$, and let $U$ be a finite dimensional
$K$-space. Write $U[X]=U\otimes_K R$. Consider a family of invertible linear substitutions
in $X$, each accompanied by an automorphism of $K$ and a corresponding
semilinear bijection of $U$. On independent copies of $X$ make the same
substitution simultaneously.

\begin{lemma}\label{spec}
The rank of a stable $R$-submodule $M$ of $U[X]$ is an integral linear
combination of dimensions of finite dimensional stable $K$-subspaces of
$U[X^{(1)},\ldots,X^{(\ell)}]$, with $\ell$ allowed to vary.
\end{lemma}

\begin{proof}
Put $A_{-1}=U$. We construct a sequence of free $R$-modules
\[
 F_{b+1}\xrightarrow{f_{b+1}} F_b\longrightarrow\cdots\longrightarrow
 F_0\xrightarrow{f_0}F_{-1},\qquad F_j=A_j[X].
\]
Choose finite dimensional stable $K$-spaces $A_0\subseteq M$ and
$A_{j+1}\subseteq\ker f_j$ generating these modules over $R$. Indeed $R$ is Noetherian, so we may take all elements up to the
largest degree of a finite generating set. This degree bound is preserved
by the operations.
Each $f_j$ extends the inclusion $A_j\subseteq A_{j-1}[X]$ by $R$-linearity,
so it commutes with all the operations. Thus $\operatorname{im}f_0=M$ and
the sequence is exact at $F_0,\ldots,F_b$. The inclusions
$A_j\subseteq A_{j-1}[X]$, with a new copy of $X$ at each step,
realize the $A_j$ as spaces of the indicated kind.

For $j\geq1$, setting one variable $x$ equal to zero preserves exactness at $F_j$ if we
have exactness at both $F_j$ and $F_{j-1}$. Indeed, if $f_jv=xw$ then
$f_{j-1}w=0$, so $w=f_ju$ and $v-xu\in\operatorname{im} f_{j+1}$.
Thus after setting all $b$ variables equal to zero we still have exactness
at $F_b$. Neither $f_b$ nor $f_{b+1}$ loses rank, since ranks cannot
increase and their sum remains $\dim_K A_b$. By exactness before specialization,
\[
 \operatorname{rank}_R M=\textstyle\sum_{j=0}^{b-1}(-1)^j\dim_K A_j
                        +(-1)^b\dim_K\operatorname{im}f_b(0).
\]
The last image is stable in $A_{b-1}$ since every substitution fixes
the origin.
\end{proof}

\begin{proof}[Proof of Lemma~\ref{rank}]
Fix a prime $\ell$, and denote the $\ell$-part of a positive integer $m$
by $m_\ell$. Put $K_i=TP_i$. We prove the following assertion by induction
on $i$, $0\leq i\leq s$.

Allow any finite number of copies of $X_{i+1},\ldots,X_s$, making the
same substitutions in all the copies. Let $V$ be a $K_i$-space of
columns of length $n_s$ whose entries are homogeneous polynomials of
total degree $\nu$ in these copies over $K_i$. Suppose $V$ is stable
under the operations of Lemma~\ref{rank} at levels $1,\ldots,i$. Then
\begin{equation}\label{strong}
             \ell\mid\nu\quad\Longrightarrow\quad
             (n_i)_\ell\mid e\dim_{K_i}V .
\end{equation}
For $i=s$ we take $\nu=0$, obtaining the lemma as $\ell$ varies.

For $i=0$ there is only one case to check, namely $n_0=\ell=p$ and
$e=1$. In the row operation at level zero take $S=U$. Its $p$th power
multiplies columns by $a$ and every $X_j$ by $a^{-1}$, hence acts on
$V$ by $a^{1-\nu}$. Taking determinants we see that
$a^{(1-\nu)\dim_k V}$ is a $p$th power in $k$. Since $a\notin k^p$
and $p\mid\nu$, this proves $p\mid\dim_k V$.

Suppose $i>0$ and $\ell\mid\nu$. Put $K=K_{i-1}$ and take for $U$ the
space of all such columns of degree $\nu$ over $K$. The operations at
levels $1,\ldots,i$ act on $X_i$ by linear substitutions over $K$ and
on $U$ semilinearly. As $K_i=K(X_i)$, clearing denominators shows that
$M=V\cap U[X_i]$ has rank $\dim_{K_i}V$ over $K[X_i]$. By
Lemma~\ref{spec} it suffices to prove $(n_i)_\ell\mid e\dim_K A$ for
every finite dimensional stable $K$-space $A$ of $U$-valued polynomials
in copies of $X_i$. Applying \textup{(C)} with $H=tI$, $t\in k^\times$,
and interpolating over the infinite field $k$, we may assume that $A$
is homogeneous of degree $d$ in these copies. Put $b=\dim_K A$.

\smallskip
\noindent\emph{Case 1.} $\ell\mid d$.
In \textup{(R)} at level $i$ take $S=\operatorname{diag}(t,1,\ldots,1)$.
In each position every monomial is multiplied by an integral power of
$t$. Thus, again by interpolation, $A=\bigoplus_j A_j$, where $A_j$ is
the subspace on which the multiplier is $t^j$. The earlier operations
commute with this one, since earlier row changes act on different tensor
factors and earlier column changes involve only $X_1,\ldots,X_{i-1}$.
Consequently each $A_j$ is stable under the earlier operations.
Its total degree in the copies of $X_i,\ldots,X_s$ is $d+\nu$. By
induction, $(n_{i-1})_\ell\mid e\dim_K A_j$.

Putting $t$ in each diagonal position in turn gives the same determinant
on $A$, by conjugation by permutation matrices. The product corresponds
to $S=tI_{m_i}$, which multiplies a column by $t$ and all the matrices
$X_i,\ldots,X_s$ by $t^{-1}$. Comparing exponents gives
\[
                    (1-d-\nu)b=m_i\sum_j j\dim_K A_j .
\]
Multiplication by $e$ proves the assertion, since $\ell\nmid 1-d-\nu$
and $n_i=n_{i-1}m_i$.

\smallskip
\noindent\emph{Case 2.} $\ell\nmid d$.
In \textup{(C)} at level $i$ take $H=tI-C_i$. The matrix of this
substitution on $A$ is polynomial in $t$, with leading term $t^dI_b$.
Indeed, all but finitely many $t\in k$ are allowed, so the coefficients
belong to $A$ by interpolation. Write $C_i=I_{h_i}\otimes C(q_i)$.
Changing one block of columns at a time gives $h_i$ substitutions
conjugate by block permutations, also allowed in \textup{(C)}. If
$\Delta(t)$ is the determinant on $A$ of the first of them, the determinant
of the full substitution is $\Delta(t)^{h_i}$, of degree $db$.

The substitution by $q_i(t)H^{-1}$ also acts polynomially, since this
matrix is a direct sum of adjugates. The composite acts by $q_i(t)^d$.
Taking determinants, we get
\[
                      \Delta(t)^{h_i}\mid q_i(t)^{db}.
\]
Moreover, $\Delta(t)$ is fixed by the earlier substitutions. Indeed, they
fix $C(q_i)$ and act on $X_i$ by left multiplication or trivially.
Thus they commute with the change of the first block. If an earlier
operation acts on $K$ by $\sigma$, the matrix of this change in the
transformed basis is obtained by applying $\sigma$ to its entries.
Its determinant is therefore fixed.

Since $K^e\subseteq P_{i-1}$, we have $\Delta(t)^e\in F_{i-1}[t]$.
As $q_i$ is irreducible over $F_{i-1}$, this polynomial is a constant
times a power of $q_i$. Thus $\deg q_i$ divides $edb/h_i$, i.e.,
$n_i\mid edb$. Since $\ell\nmid d$, this completes the proof.
\end{proof}

\subsection{Adjoining a zero}

\begin{lemma}\label{onezero}
Let $P$ be a field, $B$ a division subring of $M_n(P)$ and
$f\in B[x]$ monic of positive degree. Let
$q$ be a monic factor of $\det f$ of degree $m>0$ whose coefficients,
as scalars, belong to $B$. Let
\[
           Z=Y(I_n\otimes C(q))Y^{-1},
\]
where the entries of $Y$ are independent indeterminates over $P$.
Then any division subring containing $B\otimes I_m$ and $Z$ contains
a zero of $f$, with $B$ identified with $B\otimes I_m$.
\end{lemma}

\begin{proof}
Left multiplication by $f$ on $B[x]/(q)$ is not surjective. Indeed,
$fh\equiv1\bmod q$ is impossible on taking determinants modulo $q$
over $P$. As this is a linear map on a finite dimensional right
$B$-space, there exists a nonzero $g=\sum_jg_jx^j$ of degree less
than $m$ with $fg\equiv0\bmod q$. Now $g(Z)\ne0$, since setting
$Y=I$ gives $\sum_jg_j\otimes C(q)^j\ne0$ by linear independence of
the first $m$ powers of $C(q)$. Since $q$ is central in $B[x]$, it
is a right factor of $fg$. Hence, by \eqref{linear},
\[
         0=(fg)(Z)=f\big(g(Z)Zg(Z)^{-1}\big)g(Z).
\]
This gives the required zero.
\end{proof}

\begin{proof}[Proof of Lemma~\ref{matrixstep}]
Take $k=\F_2(a,b)$, $n_0=n_1=2$, $U=C(x^2-a)$, $X_1=X$ and
$q_1=x^2-b$. Thus $Z_1=V$ and the initial ring $A$ of \S\ref{two}
is contained in $D_1$.

Suppose that the current ring $A$ is contained in $D_s$. The determinant
of $f$ is fixed by all the substitutions, hence so is each of its monic
irreducible factors over $P_s$. Indeed, replace $H$ or $S$ in a substitution
by $I+t(H-I)$ or $I+t(S-I)$, respectively. For all but finitely many
$t\in k$ this is an allowed substitution. Each coefficient of a transformed
factor is a rational function of $t$ taking only finitely many values.
It is therefore constant, and we may compare $t=0$ and $t=1$.

Thus the polynomial $q$ chosen in \S\ref{two} belongs to $F_s[x]$ and
is irreducible there. Take $q_{s+1}=q$, $n_{s+1}=n_s\deg q$ and
$X_{s+1}=Y$. The new ring is contained in $D_{s+1}$. This proves
inductively that all the rings $A$ are division rings, since they are
closed under inversion of nonsingular matrices. The rank assertion
follows from \eqref{rankconsequence} with $T=k(\sqrt a,\sqrt b)$,
$e=2$. Finally apply Lemma~\ref{onezero} with $P=P_s$ and with $B$
the division subring of $D_s$ generated by $A$ and the coefficients
of $q$. Its image is contained in the new ring by construction.
\end{proof}

\section{The example in arbitrary positive characteristic}\label{positive}

\begin{theorem}\label{pth}
Let $p$ be a prime number. There exists a countable algebraically closed
division ring $D$ of characteristic $p$ with elements $u,v$ satisfying
\[
                   u^p=a\in Z(D),\qquad v^p=b\in Z(D),\qquad vu-uv=1,
\]
such that no $p$th root of $a$ commutes with any $p$th root of $b$.
For every $v'\in D$ with $(v')^p=b$,
\[
                 M=\langle x^p-a,y-v'\rangle
\]
is a maximal left ideal of $D[x,y]$ and
$M\cap D[x]=D[x](x-u)^p$.
\end{theorem}

\begin{proof}
If we omit the condition $vu-uv=1$, we can simply replace the two
companion matrices of \S\ref{two} by $C(x^p-a)$ and $C(x^p-b)$.
To obtain also the indicated relation, we change the initial step of
\S\ref{rankproof} as follows.

Let $P_0=\F_p(a,\theta)$, where $a,\theta$ are independent indeterminates.
Put
\[
        b=(\theta^p-\theta)/a,\qquad k=\F_p(a,b),\qquad n_0=p .
\]
Let $u=C(x^p-a)$, with $ue_i=e_{i+1}$ for $0\leq i<p-1$ and
$ue_{p-1}=ae_0$ in the standard basis $e_0,\ldots,e_{p-1}$.
Put
\[
      h=\operatorname{diag}(\theta,\theta+1,\ldots,\theta+p-1),
      \qquad v=u^{-1}h .
\]
Then $hu=u(h+I)$, whence
\[
       vu-uv=I,\qquad u^p=aI,\qquad
       v^p=u^{-p}\prod_{j=0}^{p-1}(h-jI)=bI .
\]

At level zero use only the row substitution $\sigma$ given by
$\sigma(\theta)=\theta+1$, $\sigma(a)=a$. At all subsequent levels
extend it by
\[
       \sigma(X_j)=S_j^{-1}X_j,\qquad S_j=u\otimes I_{n_j/p}
       \quad(j\geq1),
\]
where $S_0=u$. Include this substitution in \textup{(R)} in the
definitions of $F_s,D_s$, also for $s=0$. Thus $F_0=k$, since
$\theta$ has $p$ distinct translates and $\theta^p-\theta=ab$.
Moreover, $u,v\in D_0$ since $\sigma(h)=u^{-1}hu$.
For $i\geq1$ use the substitutions of \S\ref{rankproof}, with
$n_i=n_{i-1}\deg q_i$.

We check Lemma~\ref{rank} for $T=k$, $e=1$ and for
$T=k(a^{1/p},b^{1/p})$, $e=p$. The field $TP_s$ in the second case
has degree $p^2$ over $P_s$. Indeed,
\[
                 P_s^p(a,b)=P_s^p(a,\theta),
\]
and $P_s$ is rational over $\F_p$ in $a,\theta$ and the entries of
the $X_j$. Thus $[P_s^p(a,\theta):P_s^p]=p^2$. The substitutions
extend by fixing $T$.

In the proof of Lemma~\ref{rank} only the case $i=0$ of \eqref{strong}
requires verification, and only for $\ell=p$, $e=1$. The new row operation
commutes with the later row operations, since they act on different tensor
factors. Write the operation on $V$ in a basis as $w\mapsto A\sigma(w)$,
where now $\sigma$ acts on the coordinates in $P_0$. Its $p$th power
multiplies columns by $a$ and replaces every $X_j$ by $a^{-1}X_j$.
Thus, writing $b'=\dim_{P_0}V$, we get
\[
                 \prod_{j=0}^{p-1}\sigma^j(\det A)=a^{(1-\nu)b'} .
\]
The order at $a=0$ over $\F_p(\theta)$ is the same for all factors on
the left. As $p\mid\nu$, it follows that $p\mid b'$, as required.
Thus each $D_s$ is a division ring. Given a monic nonconstant
$f\in D_s[x]$, take $q_{s+1}$ to be any monic irreducible factor of
$\det f$ over $F_s$. Here $\det f\in F_s[x]$ by the substitution rules.
Since $F_s\subseteq Z(D_s)$, Lemma~\ref{onezero} gives a zero of $f$
in $D_{s+1}$. As in \S\ref{two}, we can therefore arrange that
$D=\bigcup_sD_s$ is a countable algebraically closed division ring.

We claim that if $A,B\in M_d(D)$ commute and $A^p=aI$, $B^p=bI$, then
$p\mid d$. Indeed, choose a common stage $s$ for their entries, so that
$A,B$ are matrices of size $dn_s$ over $P_s$. Put $L=TP_s$, with
$T=k(a^{1/p},b^{1/p})$. The $P_s$-space of columns becomes an $L$-space
by letting $a^{1/p},b^{1/p}$ act by $A,B$. It is thus a direct sum
of $dn_s/p^2$ copies of $L$. On extending scalars from $P_s$ to $L$
each copy becomes
\[
      L\otimes_{P_s}L\simeq L[\epsilon,\eta]/(\epsilon^p,\eta^p),
\]
where $\epsilon,\eta$ act by $A-a^{1/p}I,B-b^{1/p}I$, respectively.
Their common annihilator is spanned by $\epsilon^{p-1}\eta^{p-1}$.
Hence the common eigenspace over $L$ has dimension $dn_s/p^2$. Lemma~\ref{rank} applies to $d$ blocks of columns
with the same operations on each block. This follows by projecting onto
the first block and using induction on $d$ for the kernel. Thus
$n_s\mid p(dn_s/p^2)$, proving the claim. Taking $d=1$ rules out
commuting $p$th roots.

Finally, as in \S\ref{two}, substitution of $v'$ for $y$ on the right
gives
\[
          D[x,y]/M\simeq D[x]/D[x](x^p-a)
\]
as left $D[x]$-modules. Both $x^p-a$ and $y^p-b$ are central and belong
to $M$, so they annihilate this quotient. On any nonzero quotient of it
as a $D[x,y]$-module, $x,y$ act on row vectors by right multiplication
by commuting matrices as in the claim. Consequently its dimension over
$D$ is divisible by $p$, hence is $p$. This proves maximality. The
intersection is not maximal since $x^p-a=(x-u)^p$.
\end{proof}

In particular $x^p-a$ has no zero in $\cent_D(v)$, proving
Theorem~\ref{main} in positive characteristic.

\section{The number of variables}\label{several}

For the proof of Theorem~\ref{many} we shall use a variant of the
construction in \S\ref{rankproof}. Instead of adjoining a zero of a single
irreducible polynomial we shall embed a finite extension of the field
$F_{i-1}$ in $D_i$. The point here is that the extension need not be
simple. We first explain why this is relevant to the problem.

\subsection{Finite extensions of the center}

Let $D$ be a division ring with center $F$. We say that $D$ is
\emph{locally finite over $F$} if each finite subset of $D$ is contained
in a finite dimensional $F$-subalgebra of $D$. Such a subalgebra is
necessarily a division ring.

\begin{proposition}\label{criterion}
Suppose that $D$ is locally finite over $F$, or that $D$ is
algebraically closed and algebraic over $F$. Then $\NS_n(D)$ holds if
and only if every finite extension of $F$ generated by at most $n$
elements is embeddable in $D$ over $F$.
\end{proposition}

\begin{proof}
Write $R_n=D[x_1,\ldots,x_n]$. Suppose first that $\NS_n(D)$ holds
and let $L=F(b_1,\ldots,b_n)$ be a finite extension of $F$. The kernel
of the homomorphism
\[
             R_n\longrightarrow D\otimes_F L,\qquad x_i\mapsto 1\otimes b_i
\]
is contained in a maximal left ideal. Thus all the relations over $F$
among the $b_i$ hold at some point of $D_c^n$, giving an $F$-embedding
of $F[b_1,\ldots,b_n]=L$ in $D$.

Conversely, let $V$ be a simple left $R_n$-module. By the theorem of
Amitsur and Small \cite{AS}, $\dim_D V<\infty$. We claim that the
action of each $x_i$ on $V$ is algebraic over $F$. Indeed, if $D$ is
locally finite over $F$, the entries of a matrix representing this action
lie in a finite dimensional $F$-subalgebra, so the assertion follows by
considering powers of the matrix. In the second case take a composition
series of $V$ as a $D[x_i]$-module. Each factor is one-dimensional over
$D$ by algebraic closedness. Thus $x_i$ acts on each factor by right
multiplication by an element algebraic over $F$, and the product of
the corresponding minimal polynomials annihilates $V$.

By Schur's lemma the image $L$ of $F[x_1,\ldots,x_n]$ in
$\operatorname{End}_{R_n}(V)$ is a domain. By the claim it is finite
dimensional over $F$, hence a field. Now $V$ is a simple left module
over $D\otimes_F L$. This ring is simple Artinian. Indeed, it is finite
dimensional on the left over $D$. In a nonzero two-sided ideal take a
nonzero tensor $\sum_{j=1}^m d_j\otimes c_j$ of minimal length, with
$d_1=1$. Taking commutators with $D$ and using the linear independence
of the $c_j$, we get $d_j\in F$ for all $j$. Thus the ideal contains
a unit.

By assumption $L$ embeds in $D$ over $F$. Hence $D$ itself is a simple
left $D\otimes_F L$-module, with $L$ acting by right multiplication.
All simple left modules over this ring are isomorphic, so $\dim_D V=1$.
Taking $V=R_n/M$ and writing $x_i(1+M)=a_i(1+M)$ we see that the $a_i$
commute and $M=\langle x_1-a_1,\ldots,x_n-a_n\rangle$.
\end{proof}

\begin{corollary}\label{perfect}
An algebraically closed division ring algebraic over its center is an
\AS{} ring if the center is perfect.
\end{corollary}

\begin{proof}
Every finite extension of a perfect field is simple. Thus all finite
extensions of the center embed in $D$ by algebraic closedness. Apply
Proposition~\ref{criterion} and \cite[Theorem~4.2]{CP}.
\end{proof}

\subsection{Adjoining a finite extension}

The following observation will replace the use of the companion matrix
in Case~2 of the proof of Lemma~\ref{rank}. By a polynomial map between
finite dimensional vector spaces we mean one given by polynomials in
the coordinates with respect to bases.

\begin{lemma}\label{mult}
Let $K$ be an infinite field of characteristic $p>0$, let $B$ be a
finite dimensional commutative local $K$-algebra with residue field $L$,
and let $W$ be a finite dimensional $K$-space. Suppose
$\rho:B\longrightarrow\operatorname{End}_K(W)$ is a multiplicative
polynomial map, homogeneous of degree $d$, with $\rho(1)=1$. Then for
every prime $\ell$ not dividing $d$,
\[
                         [L:K]_\ell\mid\dim_K W .
\]
\end{lemma}

\begin{proof}
Take a composition series of $W$ over the commutative $K$-algebra
generated by the $\rho(b)$, $b\in B$. Each simple factor is isomorphic
to a finite extension field $H$ of $K$, on which $\rho(b)$ acts by multiplication by
$\chi(b)\in H$. The map $\chi:B\to H$ is again polynomial,
multiplicative and homogeneous of degree $d$. Indeed, restriction to
an invariant subspace and passage to a quotient preserve polynomial
dependence, as is seen by choosing a basis adapted to the series.
It suffices to prove that $[L:K]_\ell\mid[H:K]$.

Fix an algebraic closure $\Omega$ of $K$ containing $H$. Choose $b\in B$
so that, writing $c$ for its residue, the following hold.
\begin{enumerate}
\item The elements $\tau(c)$, for the distinct $K$-embeddings
$\tau:L\to\Omega$, are distinct.
\item Whenever $H\tau(L)/H$ is inseparable, $\tau(c)$ is inseparable
over $H$.
\end{enumerate}
Indeed, the equalities excluded in (1) define proper $K$-subspaces of
$L$. For (2) we omit, for each of the indicated embeddings, the inverse
image of the separable closure of $H$ in $\Omega$, again a proper
$K$-subspace. There are only finitely many such subspaces.

The monic polynomial $\chi(t\cdot1-b)\in H[t]$ has degree $d$. Every
zero of it is of the form $\tau(c)$. To see this, extend the coordinate
polynomials to $\Omega$. Multiplicativity is a polynomial identity since
$K$ is infinite, so a zero $\lambda$ makes $\lambda\cdot1-b$ a nonunit
in $B\otimes_K\Omega$. Reduction modulo a maximal ideal gives the
required embedding of $L$, since the residue field is $\Omega$ and the
maximal ideal of $B$ is nilpotent.

Some irreducible factor has degree prime to $\ell$. Take a zero
$\tau(c)$ of this factor. Thus $\ell\nmid[H(\tau(c)):H]$. By (1) the
separable degrees of $H\tau(L)$ and $H(\tau(c))$ over $H$ are equal,
since distinct $H$-embeddings of the former have different restrictions
to the latter. For $\ell\ne p$ it follows that $\ell\nmid[H\tau(L):H]$.
For $\ell=p$ the same conclusion follows from (2), since $\tau(c)$ is
then separable over $H$. Finally,
\[
           [L:K]\mid[H\tau(L):K]=[H\tau(L):H][H:K],
\]
as desired.
\end{proof}

\begin{proposition}\label{omit}
Let $p$ be a prime number and let $r\geq1$. There exists a countable
division ring $D$ of characteristic $p$, locally finite over its center
$F$, with $a_1,\ldots,a_{r+1}\in F$ such that
\[
          E=F(a_1^{1/p},\ldots,a_{r+1}^{1/p}),\qquad [E:F]=p^{r+1},
\]
and such that a finite extension $L$ of $F$ embeds in $D$ over $F$ if
and only if $E\not\subseteq L$.
\end{proposition}

Here and below we take the finite extensions in a fixed algebraic
closure. Since $E/F$ is purely inseparable, containment of $E$ is
independent of the choice of a copy of $L$.

\begin{proof}
Let $k=\F_p(a_1,\ldots,a_{r+1})$, where the $a_j$ are independent
indeterminates, and put $T_0=k(a_1^{1/p},\ldots,a_{r+1}^{1/p})$.
We use the notation and substitutions of \S\ref{rankproof}, starting with
$P_0=F_0=D_0=k$, $n_0=1$. Put $E_i=T_0F_i$.

At the $i$th step choose a finite extension $L_i/F_{i-1}$ not containing
$E_{i-1}$, and put $m_i=[L_i:F_{i-1}]$, $n_i=n_{i-1}m_i$.
In place of $C_i$ use all the matrices
\[
          C_i(b)=I_{n_{i-1}}\otimes R_i(b),\qquad b\in L_i,
\]
where $R_i(b)$ is the matrix of multiplication by $b$ in a fixed
$F_{i-1}$-basis of $L_i$. In \textup{(C)} take all $H$ commuting with
these matrices. Keep \textup{(R)} and the definitions of $P_i,F_i,D_i$
unchanged. Thus $b\mapsto X_i C_i(b)X_i^{-1}$ embeds $L_i$ in $D_i$
over $F_{i-1}$.

We first note that if $L/F_i$ is finite, then $P_i\otimes_{F_i}L$ is
a field. Indeed, this finite dimensional commutative $P_i$-algebra has
only finitely many maximal ideals. Fix one of them, say $J$. Each
substitution, extended by the identity on $L$, fixes $J$. To see this,
replace the matrix $H$ or $S$ defining the substitution by
$I+t(H-I)$ or $I+t(S-I)$, respectively. For all but finitely many
$t\in k$ this gives an allowed substitution. In coordinates relative
to an $F_i$-basis of $L$ the reduced row echelon matrix of the image
of $J$ is obtained by applying the substitution to that of $J$.
Its entries are rational functions of $t$ taking only finitely many
values, hence are constant. Comparison at $t=0,1$ proves the assertion.
Consequently all entries of the reduced matrix belong to $F_i$.
If $J\ne0$, one of its rows gives a nonzero element of $L$ in $J$,
a contradiction.

It follows also that degrees of finite extensions of $F_i$ are preserved
on extending scalars to $F_j$, $j\geq i$, since $P_j/P_i$ is purely
transcendental. In particular $[E_i:F_i]=p^{r+1}$ for every $i$.

\smallskip
\noindent\emph{The dimension calculation.}
We claim that Lemma~\ref{rank} holds with the new substitutions for
\[
                      (T,e)=(k,1),\quad (T_0,p^r).
\]
In the proof of that lemma only Case~2 has to be changed. Retain
the notation of the proof, in particular $K=TP_{i-1}$, $\ell\nmid d$,
and put
\[
                 B=K\otimes_{F_{i-1}}L_i .
\]
This is a local algebra with residue field $L'=KL_i$. Indeed,
$P_{i-1}\otimes_{F_{i-1}}L_i$ is a field by the preceding argument,
and $K^p\subseteq P_{i-1}$. The $p$th power of every element of $B$
therefore belongs to this subfield. In particular the kernel of the
multiplication map $B\to L'$ consists of elements of $p$th power zero. We have
\begin{equation}\label{loss}
                          m_i\mid e[L':K].
\end{equation}
For $T=k$ this is clear. For $T=T_0$, preservation of degrees over
$P_{i-1}$ gives
\[
         [L':K]=[E_{i-1}L_i:E_{i-1}]
                =m_i\,\frac{[E_{i-1}L_i:L_i]}{p^{r+1}}.
\]
The numerator in the fraction is a power of $p$ greater than one, by
the choice of $L_i$.

Divide $X_i$ into $n_{i-1}$ blocks of $m_i$ columns. Independent
scalings of the blocks and permutations of the blocks are allowed in
\textup{(C)}. Thus $A$ is the direct sum of its spaces $A_{\mathbf d}$
of multidegree $\mathbf d=(d_1,\ldots,d_{n_{i-1}})$ in these blocks,
counting all copies of $X_i$. Since $\sum_j d_j=d$, for each such
multidegree there is a $j$ with $\ell\nmid d_j$.

Multiply the $j$th block on the right by $R_i(b)$, leaving the other
blocks unchanged. For $0\ne b\in L_i$ this is an allowed substitution,
and it preserves $A_{\mathbf d}$. Its action extends to a multiplicative
polynomial map
\[
              B\longrightarrow\operatorname{End}_K(A_{\mathbf d})
\]
homogeneous of degree $d_j$. Indeed, the entries of $R_i(b)$ are linear
in the coordinates of $b$. Invariance of the subspace is a polynomial
condition on these coordinates, and holds for every nonzero tuple over
the infinite field $F_{i-1}$, hence for every tuple over $K$.
By Lemma~\ref{mult} and \eqref{loss},
\[
                      (m_i)_\ell\mid e\dim_K A_{\mathbf d}.
\]
The spaces corresponding to any orbit $\mathcal O$ of multidegrees
under permutations of the blocks have the same dimension. Also
\[
                d|\mathcal O|=n_{i-1}\sum_{\mathbf d\in\mathcal O}d_1 ,
\]
so $(n_{i-1})_\ell$ divides $|\mathcal O|$. Summing over the orbits
gives $(n_i)_\ell\mid e\dim_K A$, proving the claim.

\smallskip
\noindent\emph{The division ring.}
Taking $T=k$ shows as before that $D=\bigcup_i D_i$ is a countable
division ring. Choose the $L_i$ so that every finite extension of each
$F_s$ not containing $E_s$ is eventually embedded. More precisely, list
these extensions up to $F_s$-isomorphism as $L_{sj}$, $j\geq0$.
There are only countably many multiplication tables. Consider the pairs
$(s,j)$ in order of increasing $s+j$, beginning at step $1$. At the
corresponding step $i$ take $L_i=F_{i-1}L_{sj}$. Here $s<i$, and
$[E_{i-1}L_i:L_i]=[E_s L_{sj}:L_{sj}]>1$ by preservation of degrees.

Put $F=\bigcup_i F_i$. Clearly $F\subseteq Z(D)$. There are infinitely many
steps with $m_i>1$, since the separable extensions
$\F_{p^j}(a_1,\ldots,a_{r+1})/k$, $j>1$, occur on the list for $F_0$
and retain their degrees. If $A\in D_s$ is central in $D$, choose such a step
$i>s$. Then $A$, tensored with an identity matrix, commutes with
$X_i C_i(b)X_i^{-1}$ for $b\in L_i\setminus F_{i-1}$. Specializing
$X_i$ shows that it commutes with every conjugate of the nonscalar
matrix $C_i(b)$ over $P_{i-1}$. It is therefore scalar. Indeed, some
conjugate has a nonzero off-diagonal entry. Conjugating further by
$\operatorname{diag}(t_1,\ldots,t_{n_i})$ and comparing the coefficients
of the distinct Laurent monomials $t_j/t_l$, $j\ne l$, shows that $A$
commutes with the corresponding matrix unit. Permuting the indices
gives all off-diagonal matrix units. Thus $A\in F_s$ and $F=Z(D)$.

Each $D_i$ is finite dimensional over $F_i$. Indeed, matrices in $D_i$
linearly independent over $F_i$ remain independent over $P_i$. In a
shortest dependence normalize one coefficient to $1$, apply a
substitution, undo the common conjugation and subtract. By minimality
all coefficients are fixed, a contradiction. It follows that $D$ is
locally finite over $F$, by taking the $F$-span of $D_i$.

Put $E=T_0F$. Then $[E:F]=p^{r+1}$, since any dependence over $F$
among the basis monomials would already occur at a finite stage. If $E$ embedded in $D$ over $F$, all the
images of the $a_j^{1/p}$ would lie in some $D_s$. Their common
eigenspace over $T_0P_s$ has dimension $n_s/p^{r+1}$, exactly as in
\S\ref{positive}. Indeed the common annihilator of the variables in
the truncated polynomial algebra in $r+1$ variables, each of $p$th
power zero, is spanned by the product of their $(p-1)$st powers.
The dimension calculation with $e=p^r$ now gives $n_s\mid n_s/p$,
a contradiction.

Finally, let $L/F$ be finite with $E\not\subseteq L$. Take an $F$-basis
containing $1$ and choose $s$ so that the multiplication constants
belong to $F_s$. The $F_s$-span of the basis is a field $L_0$,
being a finite dimensional domain, and does not contain $E_s$.
By construction $L_0$ embeds in $D$ over $F_s$. Since
$F\otimes_{F_s}L_0\simeq L$ by the choice of basis, this embedding
extends to an $F$-embedding of $L$ in $D$.
\end{proof}

\begin{proof}[Proof of Theorem~\ref{many}]
Take $D,F,E$ as in Proposition~\ref{omit}. If $L/F$ is a finite
extension generated by $n\leq r$ elements, then
\[
        \frac{[L:F]}{[EL:E]}
        \leq\frac{[L:F]}{[F^{1/p}L:F^{1/p}]}
        =[L:FL^p]\leq p^n .
\]
Indeed, $E\subseteq F^{1/p}$, the equality follows by applying Frobenius,
and each of the $n$ generators has degree at most $p$ over $FL^p$.
Thus $E\not\subseteq L$, since otherwise the left hand side would be
$p^{r+1}$. By Propositions~\ref{criterion} and \ref{omit}, $\NS_n(D)$
holds for $n\leq r$. In particular $D$ is algebraically closed.
For $n>r$ the extension $E/F$ itself shows that $\NS_n(D)$ fails.

It remains to verify the assertion concerning contractions. Put
$R_j=D[x_1,\ldots,x_j]$. The field $F(a_2^{1/p},\ldots,a_{r+1}^{1/p})$
embeds in $D$, so there are commuting $b_2,\ldots,b_{r+1}\in D$ with
$b_j^p=a_j$. Take
\[
              M=\langle x_1^p-a_1,x_2-b_2,\ldots,x_{r+1}-b_{r+1}\rangle
                   \subseteq R_{r+1}.
\]
Since the $b_j$ commute and $x_1^p-a_1$ is central, successive substitution
on the right gives $R_{r+1}/M\simeq R_1/R_1(x_1^p-a_1)$ as left
$R_1$-modules. If a nonzero quotient of this module as an $R_{r+1}$-module has
dimension $d$ over $D$, the $x_j$ act by commuting matrices of size $d$
whose $p$th powers are $a_jI$. Indeed, all the $x_j^p-a_j$ belong to $M$ and are central.
As in the proof of Theorem~\ref{pth}, the common eigenspace over
$T_0P_s$ at a sufficiently large stage $s$ has dimension
$dn_s/p^{r+1}$. Thus $n_s\mid p^r(dn_s/p^{r+1})$, so $p\mid d$ and
$d=p$. This proves maximality.

Since the class of $1$ generates $R_{r+1}/M$ even over $R_1$, we have
$\dim_D R_k/(M\cap R_k)=p$ for $1\leq k\leq r$. Thus none of these
contractions is maximal, by $\NS_k(D)$. For $n>r+1$ take the inverse
image of $M$ under the epimorphism $R_n\to R_{r+1}$ fixing
$x_1,\ldots,x_r$, mapping $x_n$ to $x_{r+1}$ and mapping all the
remaining variables to zero. For $k<n$ the image of $R_k$ is then
$R_{\min(k,r)}$, as required.
\end{proof}

\newpage
\section{An example in characteristic zero}\label{zero}

By Corollary~\ref{perfect}, our division ring in characteristic zero
will necessarily contain elements transcendental over its center.
The following is the characteristic zero version of Theorem~\ref{squares}.
We write $[a,b]=ab-ba$ and denote the centralizer of a subset $S$ of
a division ring $D$ by $\cent_D(S)$.

\begin{theorem}\label{charzero}
There exists a countable algebraically closed division ring $D$ of
characteristic zero with the following properties.
\begin{enumerate}
\item Every commutative centralizer in $D$ is an algebraically closed
field. In particular, this holds for the center and for every maximal
commutative subfield of $D$.
\item There exist $s,t,z\in D$ with $[s,t]=[s,z]=0$ and $[t,z]\ne0$
such that the polynomial
\[
                              f(x)=(x-t)^2-z
\]
has no zero in $\cent_D(s)$.
\item There exists a maximal left ideal $M$ of $D[x,y]$ such that
$M\cap D[x]=D[x](x-s)^2$.
\end{enumerate}
\end{theorem}

Observe that the conclusion in (3) is precisely the one we obtained in
characteristic two. The second generator of $M$ will be slightly different.

\begin{proposition}\label{ideal}
Let $D$ be an algebraically closed division ring and let $s,t,z,f$
satisfy (2) of Theorem~\ref{charzero}. Then
\[
                          J=\langle x-s,f(y)\rangle
\]
is a maximal left ideal of $D[x,y]$, and $J\cap D[y]=D[y]f(y)$ is
not maximal in $D[y]$. If in addition $[s,u]=1$ and $[t,u]=0$
for some $u\in D$, we may take in (3)
\[
            M=\langle (x-s)^2,\ y-t+u-(z-u^2)(x-s)\rangle .
\]
\end{proposition}

\begin{proof}
Since $s$ commutes with the coefficients of $f$, substitution of $s$
on the right for $x$ identifies $D[x,y]/J$ with $D[y]/D[y]f(y)$ as a
left $D[y]$-module. This proves the intersection assertion. The
intersection is not maximal since $f$ has a linear right factor in
$D[y]$. As in \S\ref{two}, a proper nonzero quotient of $D[x,y]/J$
would be one-dimensional over $D$, giving a zero of $f$ commuting
with $s$. Thus $J$ is maximal.

Let $e=1+J$ and $d=(y-t)e$. Then $e,d$ form a basis over $D$ and
$xd=sd$, $yd=td+ze$. Instead of $e$ take as cyclic vector $w=d-ue$.
Using $[s,u]=1$, $[t,u]=0$, we get
\[
                (x-s)w=e,\qquad (y-t+u)w=(z-u^2)e .
\]
Thus $M$ annihilates $w$. In $D[x,y]/M$ the span of the classes of
$1,x$ is stable under $x$ by the first relation and under $y$ by the
second, since $xy=yx$. Their images $w,xw$ are independent. Hence
the map $D[x,y]/M\to D[x,y]/J$ taking $1+M$ to $w$ is an isomorphism.
This proves maximality, and the intersection with $D[x]$ follows by
division by $(x-s)^2$.
\end{proof}

\begin{remark}
The term involving $x$ in the second generator cannot be omitted.
Indeed, suppose that $M$ is as in Theorem~\ref{charzero}(3) and
$y-b\in M$ for some $b\in D$. Then
$(x-s)^2b=y(x-s)^2-(x-s)^2(y-b)\in M$. Thus $[(x-s)^2,b]$ belongs
to $D[x](x-s)^2$ and has degree at most one, hence vanishes.
Comparing coefficients of $x$ gives $[s,b]=0$, since $2\ne0$.
But then the class of $x-s$ spans a proper nonzero submodule of
$D[x,y]/M$, a contradiction.
\end{remark}

\subsection{The coefficient field}\label{coefficients}

Let us explain the idea of the construction. We shall realize the two
maps $[s,-]$ and $[t,-]$ as commuting derivations $\beta_1,\beta_2$ on
a ring of series. The substitution $x=t+w$ in $f$ gives
\[
             f(t+w)=w^2-[t,w]-z.
\]
Thus we wish to solve $\beta_2w=w^2-z$ without obtaining a solution
which also satisfies $\beta_1w=0$. On the other hand, to find a zero
of an arbitrary polynomial it will suffice to solve linear differential
equations with respect to one derivation at a time.

All derivations in this subsection are on fields of characteristic zero. We use
the fact that derivations extend uniquely to algebraic extensions, so commuting
derivations remain commuting. We shall need the following elementary observation.

\begin{lemma}\label{shift}
Let $(E,\delta)$ be a differential field. Adjoin independent indeterminates
$y_{a,j}$, where $a$ runs through a set and $j\ge0$, and set
$\delta y_{a,j}=y_{a,j+1}$. In the algebraic closure of this rational
function field, any $w$ with
\[
                    \delta w\in E\big(w,(y_{a,0})_a\big)
\]
is algebraic over $E$.
\end{lemma}

\begin{proof}
Otherwise let $n\ge0$ be least such that $w$ is algebraic over
$E_n=E(y_{a,j}:j\le n)$, and let $P$ be its monic minimal polynomial
over $E_n$. Differentiate $P(w)=0$. The variables $y_{a,n+1}$ are
algebraically independent over $E_n(w)$, and $\delta w$ belongs to
$E_n(w)$. Comparing coefficients of $y_{a,n+1}$ gives
$(\dd P/\dd y_{a,n})(w)=0$ for every $a$, where the partial derivative
acts on the coefficients. Since $P$ is monic, these polynomials have
degree less than $\deg P$ and must vanish identically. In characteristic
zero this puts the coefficients of $P$ in $E_{n-1}$, with $E_{-1}=E$,
a contradiction.
\end{proof}

\begin{lemma}\label{field}
There exists a countable algebraically closed field $K$ of characteristic
zero with commuting derivations $\alpha_1,\alpha_2,\beta_1,\beta_2$ and
elements $\xi_1,\xi_2,\eta_1,\eta_2,z$ satisfying the following conditions.
\begin{enumerate}
\item On $\xi_1,\xi_2,\eta_1,\eta_2$ the derivations act as the four corresponding
partial derivatives, in the indicated order. Also
$\alpha_1 z=\alpha_2 z=\beta_1 z=0$ and $\beta_2 z\ne0$.
\item For every nonzero $K$-linear combination $\delta$ of the four
derivations, every $n\ge1$ and every $B\in M_n(K)$, $c\in K^n$, the system
\[
                          \delta Y=BY+c
\]
has a solution in $K^n$ with first coordinate nonzero.
\item The equations
\begin{equation}\label{forbidden}
                 \beta_1 w=0,\qquad \beta_2 w=w^2-z
\end{equation}
have no common solution in $K$.
\end{enumerate}
\end{lemma}

\begin{proof}
Start with the algebraic closure of
$\Q(\xi_1,\xi_2,\eta_1,\eta_2,z_0,z_1,\ldots)$, all generators independent.
Define the derivations as in (1), with $\beta_2 z_j=z_{j+1}$ and the
other three derivations zero on the $z_j$. Put $z=z_0$. Already the second
equation in \eqref{forbidden} has no solution here. Indeed, by
Lemma~\ref{shift} a solution would be algebraic over
$\Q(\xi_1,\xi_2,\eta_1,\eta_2)$, whereas $z=w^2-\beta_2 w$ is transcendental over
this field.

Let $E$ be an algebraically closed field reached in the construction.
We solve one system in (2) over an extension of $E$. Renumber the four
derivations as $D_0,D_1,D_2,D_3$ so that
$\delta=\sum_{j=0}^3 a_jD_j$ with $a_0\ne0$. Adjoin independent
$n$-tuples $Y_\lambda$ for $\lambda\in\N^3$, where $0\in\N$. For
$1\le j\le3$ set $D_jY_\lambda=Y_{\lambda+e_j}$, and define
\[
 D_0Y_\lambda=D_1^{\lambda_1}D_2^{\lambda_2}D_3^{\lambda_3}
 \left(a_0^{-1}\left(BY_0+c-\sum_{j=1}^3 a_jY_{e_j}\right)\right).
\]
The three derivations on the right have already been defined and commute.
This prescription gives $D_jD_0Y_\lambda=D_0Y_{\lambda+e_j}$, so all
four derivations commute. Moreover $Y_0$ solves the given system. Pass to
the algebraic closure.

At least one of $\beta_1,\beta_2$ is among $D_1,D_2,D_3$. With respect to
that derivation the new indeterminates are disjoint strings as in
Lemma~\ref{shift}, indexed by the two remaining coordinates and the vector
component. A common solution of \eqref{forbidden} would have its derivative
in $E(w)$ for this derivation, so would already belong to $E$. Thus (3)
is preserved.

Each field is countable. Solve successively all systems over the initial
field, take the union, and repeat with all systems over the resulting field.
After countably many such rounds the union has the required properties.
\end{proof}

In particular, for $\delta$ as in Lemma~\ref{field}(2), if
$L=\sum_{j=0}^m c_j\delta^j$ with $c_j\in K$, $m>0$ and $c_m\ne0$,
then $L\colon K\to K$ is onto and has a nonzero kernel. Indeed, write
$L(y)=b$ as a first order system in $y,\delta y,\ldots,\delta^{m-1}y$ and
apply Lemma~\ref{field}(2), also when $b=0$.

\subsection{A division ring of Puiseux series}\label{seriessec}

Take $K$ from the construction in Lemma~\ref{field} and put
\[
             \series_N=K((h^{1/N})),\qquad
             \series=\bigcup_{N\ge1}\series_N
\]
as additive groups. Extend the derivations coefficientwise. We use the
deformation by commuting derivations (cf.\ \cite[Theorem~8]{G}), with product
\begin{equation}\label{star}
  a*b=\sum_{i,j\ge0}\frac{h^{i+j}}{i!j!}
       \big(\alpha_1^i\alpha_2^j a\big)
       \big(\beta_1^i\beta_2^j b\big),
\end{equation}
where the products on the right are ordinary products of series.
Every coefficient is a finite sum. To see associativity, write
$P=\alpha_1\otimes\beta_1+\alpha_2\otimes\beta_2$ and denote by $P_{ij}$
the corresponding operator on factors $i,j$ of a triple tensor product.
By the product rule both bracketings of $a*b*c$ are obtained by applying
\[
                   \exp\big(h(P_{12}+P_{13}+P_{23})\big)
\]
to $a\otimes b\otimes c$ and then multiplying the three factors in the
ordinary way. Here the three operators commute. The element $1$ is the
identity and the powers $h^q$, $q\in\Q$, are central in $\series$.

Write $v(a)$ for the least exponent of a nonzero series and $v(0)=\infty$.
The leading term of $a*b$ is the ordinary product of the leading terms.
Each $\series_N$ is complete for $v$. Every nonzero series in $\series_N$
has a two-sided inverse there, since multiplying on either side by the
ordinary inverse of its leading term gives $1$ plus a series of positive
value, to which the geometric series applies. Thus $\series$ is a division
ring. We suppress the star from now on. For $v(a)\ge0$ denote its constant
coefficient by $\bar a$. This reduction is a ring homomorphism to $K$.
Note that the constant series do not form a subring. For instance,
$\xi_1*\eta_1=\xi_1\eta_1+h$, with ordinary multiplication on the right.

Put
\[
                  s=h^{-1}\xi_1,\quad t=h^{-1}\xi_2,\quad u=\eta_1 .
\]
Directly from \eqref{star}, for $i=1,2$ and $a\in\series$ we have
\begin{equation}\label{brackets}
         [h^{-1}\xi_i,a]=\beta_i a,\qquad [\eta_i,a]=-h\alpha_i a .
\end{equation}
Consequently $[s,u]=1$, $[s,t]=[s,z]=[t,u]=0$, and $[t,z]=z_1\ne0$.

\begin{proposition}\label{nozero}
The polynomial $f(x)=(x-t)^2-z$ has no zero in $\cent_{\series}(s)$.
\end{proposition}

\begin{proof}
Write a putative zero as $t+w$. Since the coefficients stand on the left,
\[
  f(t+w)=(t+w)^2-2t(t+w)+t^2-z=w^2-\beta_2 w-z .
\]
Also $\beta_1 w=0$. If $v(w)<0$ then $v(w^2)<v(\beta_2 w)$ and
$v(w^2)<v(z)$. If $v(w)>0$, both $w^2$ and $\beta_2w$ have positive
value. Thus $v(w)=0$. Reduction gives
$\beta_1\bar w=0$ and $\beta_2\bar w=\bar w^2-z$, contrary to
Lemma~\ref{field}.
\end{proof}

We can exhibit a zero of $f$ in $\series$.
Choose $0\ne g\in K$ with $\beta_2^2 g=zg$ by Lemma~\ref{field}(2).
As $\alpha_1 z=\alpha_2 z=0$, multiplication by $z$ on the left in
\eqref{star} is ordinary multiplication. Hence, with the inverse taken in $\series$,
\[
       f(gtg^{-1})g=gt^2-2tgt+t^2g-zg
                     =[t,[t,g]]-zg=0 .
\]
We next show that every nonconstant polynomial over $\series$ has a zero.

\section{Algebraic closedness of the division ring of series}\label{zeroseries}

We shall use the Newton--Puiseux method. In the commutative case,
having found the first few terms of a zero, one proceeds to find the
next term. Here it may happen that a conjugate of the sum already
obtained is a zero. We first give a sufficient condition for this to happen. For a
different version of the Newton--Puiseux theorem, concerning skew
polynomials over a commutative field, see \cite{PV}.

For $b=\sum b_qh^q$ let $\lambda$ be the first exponent for which
at least one of the four derivations does not vanish on $b_\lambda$. Put $\gamma(b)=1+\lambda$,
and put $\gamma(b)=\infty$ if there is no such exponent. Write
$\Delta_b(g)=gb-bg$. By \eqref{star},
\begin{equation}\label{estimate}
                  v(\Delta_b(g))\ge v(g)+\gamma(b).
\end{equation}
Indeed the terms of $b$ before $\lambda$ are central. For finite $\gamma(b)$
and $v(g)\ge r$, the coefficient of $h^{r+\gamma(b)}$ in $\Delta_b(g)$ is
$\delta(g_r)$, where $g_r$ is the coefficient at $r$ and
\begin{equation}\label{ham}
  \delta=\sum_{i=1}^2\big((\beta_i b_\lambda)\alpha_i
                                -(\alpha_i b_\lambda)\beta_i\big).
\end{equation}
This derivation is nonzero, as is seen by applying it to the four
coordinates $\xi_1,\xi_2,\eta_1,\eta_2$.

Let $F\in\series[x]$ be nonconstant. At a given $b\in\series$ write
\begin{equation}\label{expansion}
             F(x)=\sum_{j=0}^n a_j(x-b)^j,\qquad a_0=F(b).
\end{equation}
This follows by expanding the powers of $(x-b)+b$, since $x-b$ commutes
with $b$. Suppose $a_0\ne0$ and put
\[
               \rho=\max_{j\ge1,\ a_j\ne0}
                       \frac{v(a_0)-v(a_j)}{j}.
\]
We distinguish two cases according as commutators can enter the
calculation at this value or only at higher values.

\begin{lemma}\label{conjugate}
If $\rho\ge\gamma(b)$, then a conjugate of $b$ is a zero of $F$.
\end{lemma}
\begin{proof}
Consider the additive operator
\[
      \Phi(g)=\sum_j a_j\Delta_b^j(g)=F(gbg^{-1})g\qquad(g\ne0).
\]
Indeed, right multiplication by $b$ commutes with all left multiplications.
Substituting this operator for $x$ in \eqref{expansion} gives $\Phi$,
and the last equality follows from \eqref{linear}.

Write $\gamma=\gamma(b)$ and $\mu=\min_j(v(a_j)+j\gamma)$. The minimum
is attained at some $j>0$ by the hypothesis on $\rho$. For $v(g)\ge r$,
\eqref{estimate} gives $v(\Phi(g))\ge r+\mu$, and the coefficient there is
\[
             L(g_r),\qquad
             L=\sum_{v(a_j)+j\gamma=\mu}\lc(a_j)\delta^j ,
\]
where $\lc$ denotes leading coefficient and $\delta$ is given by \eqref{ham}.
Indeed, at each iteration of $\Delta_b$ the coefficient at the new lower
bound is obtained by applying $\delta$ to the coefficient at the old one.
By the observation following Lemma~\ref{field}, $L$ is onto and has a
nonzero kernel, since it has positive order.

Take $N$ such that $b$ and all $a_j$ belong to $\series_N$. Then
$\gamma,\mu\in\frac1N\Z$. Choose $0\ne g_0\in\ker L$. Having chosen
$g_0,\ldots,g_{(k-1)/N}$, choose $g_{k/N}$ so that $L(g_{k/N})$ cancels
the coefficient at $\mu+k/N$ of $\Phi$ applied to the partial sum.
No earlier coefficient is changed. Thus $g=\sum_{k\ge0}g_{k/N}h^{k/N}$
satisfies $\Phi(g)=0$, as required.
\end{proof}

\begin{lemma}\label{newton}
Suppose $\rho<\gamma(b)$. Write $m=v(a_0)$ and set
\[
                 P(T)=\sum_j \res{h^{j\rho-m}a_j}\, T^j\in K[T].
\]
Then $P$ is nonconstant and $P(0)\ne0$. If $c\in K$ is a zero of $P$ of
multiplicity $l$, set $b'=b+h^\rho c$. Either $F(b')=0$ or the next value
$\rho'$ is strictly greater than $\rho$. In the latter case, if another
step of this lemma is needed, its polynomial has degree at most $l$.
\end{lemma}
\begin{proof}
The first assertions follow from the choice of $\rho$. We have
$\gamma(b')\ge\min(\gamma(b),1+\rho)>\rho$. Put $Y=h^{-\rho}(x-b')$.
For $v(u)\ge0$ the identity
\[
             Yu=uY+h^{-\rho}\Delta_{b'}(u)
\]
has error term of positive value. Thus polynomials in $Y$ with integral
coefficients on the left can be reduced coefficientwise to the ordinary
polynomial ring $K[T]$. Indeed, moving a coefficient past $Y$ only adds a
term vanishing on reduction. The expansion in $Y$ is unique by its leading
term in $x$.

Writing $F=\sum a'_j(x-b')^j$, we have
\[
        h^{-m}F=\sum_j h^{j\rho-m}a_j(Y+c)^j
               =\sum_j h^{j\rho-m}a'_jY^j .
\]
The left sum reduces to $P(T+c)$, whose first nonzero coefficient has
degree $l$. Thus $v(a'_j)+j\rho\ge m$ for all $j$, with strict inequality
at $0$ and equality at $l$. If $a'_0\ne0$, set $e=v(a'_0)-m>0$. Then
\[
          \frac{v(a'_0)-v(a'_l)}l=\rho+\frac el,\qquad
          \frac{v(a'_0)-v(a'_j)}j\le\rho+\frac ej
                           \quad(j>l,\ a'_j\ne0).
\]
Hence $\rho'>\rho$ and no index greater than $l$ attains the next maximum.
\end{proof}

\begin{theorem}\label{ac}
The division ring $\series$ is algebraically closed.
\end{theorem}
\begin{proof}
Start with $b=0$. Until a zero is found or Lemma~\ref{conjugate} applies,
repeat Lemma~\ref{newton} using algebraic closedness of $K$. We check that
an infinite iteration converges in a single $\series_N$.

At any step take a common denominator $N$ for $b$ and the coefficients
of $F$. Enlarge it only if $\rho\notin\frac1N\Z$. At such a step, if
$d=\deg P$, then $l<d$. Indeed, otherwise $P$ is a scalar multiple of
$(T-c)^d$. Since $c\ne0$ and the characteristic is zero, its coefficient
of degree $d-1$ is nonzero. Thus both $d$ and $d-1$ give equality in
$v(a_j)+j\rho\ge m$, yielding $\rho=v(a_{d-1})-v(a_d)\in\frac1N\Z$.

Consequently every enlargement entails a strict drop in the next degree,
and the degrees never increase. The denominators therefore stabilize.
The strictly increasing correction values tend to infinity in the resulting
discrete group, as do the strictly increasing values $v(F(b))$. Completeness
of $\series_N$ and continuity of evaluation give a zero of $F$.
\end{proof}

\section{Commutative centralizers}\label{finish}

\begin{proposition}\label{comm}
If $S\subseteq\series$ and $E=\cent_{\series}(S)$ is commutative, then
$E$ is algebraically closed.
\end{proposition}
\begin{proof}
Put $E_N=E\cap\series_N$. This is a complete discretely valued field,
since it is closed in $\series_N$ and contains $h^{1/N}$. We first show
that its residue field $k_N\subseteq K$ is algebraically closed.

Let $P$ be a monic irreducible polynomial over $k_N$. It has a simple zero
$c$ in $K$, by characteristic zero. Lift $P$ to a monic polynomial $G$
over the valuation ring of $E_N$. There is a unique integral zero of $G$
in $\series_N$ with residue $c$. Indeed, starting with $c$, adding
$h^{j/N}a$ at step $j>0$ changes the coefficient of $G$ at $j/N$ by
$P'(c)a$, leaving all earlier coefficients unchanged. This follows by
expanding each power, since the residue multiplication is commutative.

Call this zero $b$. For $0\ne y\in S$ the element $yby^{-1}$ is
also a zero with residue $c$, since $y$ commutes with the coefficients and
leading coefficients multiply in $K$. Although $y$ may lie outside
$\series_N$, the same uniqueness argument applies in any $\series_M$ with
$N\mid M$ containing $y$. Hence $b$ centralizes $S$, so $c\in k_N$.

We may now run the ordinary commutative Newton--Puiseux argument in $E$.
Given a nonconstant polynomial over $E$, take $N$ so that its
coefficients belong to $E_N$, and start with $b=0$. Form $\rho$ as in \S\ref{zeroseries}, enlarging $N$ only when needed to include
$h^\rho$. The polynomial $P$ of Lemma~\ref{newton} has coefficients in
$k_N$. Lift any of its zeros to a unit $c'$ of $E_N$ and replace $b$ by
$b+h^\rho c'$. The reduction in the proof of that lemma now takes place in the
commutative field $E_N$, so there is no restriction involving $\gamma(b)$. The same degree drop as in Theorem~\ref{ac} bounds the
denominators, and completeness finishes the proof.
\end{proof}

\begin{proof}[Proof of Theorem~\ref{charzero}]
It remains to pass from $\series$ to a countable division subring,
taking care to preserve the assertion concerning commutative centralizers.

If the coefficients of a nonconstant polynomial form a commuting set $B$,
then $\cent_{\series}(\cent_{\series}(B))$ is commutative. Indeed it is
contained in $\cent_{\series}(B)$ and centralizes it. It contains $B$
and is algebraically closed by Proposition~\ref{comm}. We can thus choose
a zero commuting with every element commuting with the coefficients.

Start with the division subring of $\series$ generated over $\Q$ by
$s,t,u,z$ and the nonzero solution $g$ of $\beta_2^2 g=zg$ chosen in \S\ref{seriessec}.
At each stage choose one zero in $\series$ of every nonconstant polynomial
over the current division subring, as above whenever the coefficients
commute. Pass to the division subring generated by the current one and
these zeros. The union $D$ of the resulting countable
chain is countable and algebraically closed. If $\cent_D(S)$ is commutative,
the chosen zero of any nonconstant polynomial over it centralizes $S$, so
belongs to $\cent_D(S)$. This proves (1), since the center and each maximal
commutative subfield are centralizers. Assertion (2) is inherited from
$\series$ by Proposition~\ref{nozero}. As $[s,u]=1$ and $[t,u]=0$,
(3) follows from Proposition~\ref{ideal}. This also completes the proof
of Theorem~\ref{main}.
\end{proof}

\begin{remark}
Let $a\in D$ and $n\geq1$. Then $\cent_D(a)=\cent_D(a^n)$.
Indeed, two elements $b,c$ with the same leading term and $b^n=c^n$
are equal. Otherwise the $n$ summands in
\[
                    b^n-c^n=\sum_{i=0}^{n-1}b^i(b-c)c^{n-1-i}
\]
have the same nonzero leading term and cannot cancel. As conjugation
preserves leading terms, we may apply this to $b=a$, $c=gag^{-1}$,
for any nonzero $g\in\cent_D(a^n)$. In particular, every centralizer
contains all the $n$th roots of its elements. Thus in Theorem~\ref{charzero}(2)
one cannot replace $f$ by a polynomial of the form $x^n-a$ with
$a\in\cent_D(s)$.
\end{remark}

\newpage
\section*{Funding}

This research did not receive any specific grant from funding agencies
in the public, commercial, or not-for-profit sectors.

\section*{Declaration of competing interests}

The author has no competing interests to declare.

\section*{Declaration of generative AI and AI-assisted technologies
\texorpdfstring{\\}{}in the manuscript preparation process}

The first example in characteristic 2 was obtained by the author. The extension to arbitrary characteristic was obtained using ChatGPT model 6.3. The author has verified the
proofs and references and takes full responsibility for the content
of the article.

\end{document}